\documentclass[11pt,a4paper]{article}
\usepackage[textwidth=151mm,textheight=232mm,headheight=15pt,headsep=6mm,footskip=11mm]{geometry}
\usepackage{lmodern}
\usepackage{amsmath,amssymb,amsthm}
\usepackage{microtype}
\usepackage{xcolor,fancyhdr}
\definecolor{ink}{RGB}{26,68,101}
\usepackage[colorlinks,linkcolor=ink,citecolor=ink,urlcolor=ink,bookmarksnumbered]{hyperref}
\hypersetup{pdftitle={The Skolem problem in arbitrary order and positivity for simple recurrences},
  pdfauthor={Francesco Baccetti},pdfsubject={Zeros and nonnegativity of integer linear recurrences}}
\newtheorem{theorem}{Theorem}[section]
\newtheorem{lemma}[theorem]{Lemma}
\newtheorem{proposition}[theorem]{Proposition}
\newtheorem{corollary}[theorem]{Corollary}
\newtheorem*{inputthm}{Arithmetic Jacobian theorem (OpenAI)}
\theoremstyle{definition}
\newtheorem{example}[theorem]{Example}
\numberwithin{equation}{section}
\newcommand{\N}{\mathbb N}
\newcommand{\Z}{\mathbb Z}
\newcommand{\Q}{\mathbb Q}
\newcommand{\R}{\mathbb R}
\newcommand{\C}{\mathbb C}
\newcommand{\T}{\mathcal T}
\newcommand{\dd}{\mathrm d}
\newcommand{\dl}{\dd\!\log}
\newcommand{\av}{\operatorname{Av}}
\newcommand{\ocite}[2]{\href{https://github.com/openai/math/blob/0a7d702ba75db81ba09de7600adeefcd637588c1/lean/OAI/NumberTheory/EffectiveVojta/#1.lean}{\texttt{#2}}}
\newcommand{\proofrev}{v1.0.0}
\newcommand{\src}[2]{\href{https://github.com/fcescob/skolem/blob/\proofrev/#1.lean}{\texttt{#2}}}

\begin{document}
\thispagestyle{plain}
\begin{center}
  {\LARGE\bfseries The Skolem problem in arbitrary order\\[3pt]
  and positivity for simple recurrences\par}
  \vspace{9pt}
  {\large Francesco Baccetti\par}
  {\itshape Research conducted with GPT-6.3 Astra\par}
  \vspace{4pt}
  {\small December 2026\par}
\end{center}
\begin{abstract}
We compute the entire zero set of an integer linear recurrence of arbitrary
order. We also decide whether every term is nonnegative when the characteristic
roots are distinct and nonzero. The proofs use a uniform bound on
cancellation derived from OpenAI's arithmetic Jacobian theorem.
For positivity this bound reduces the sign of a power sum to a rotation on
a torus. A second proof search bounds the first visit to the region where
the sum is negative. The results are formalized in Lean~4.
\end{abstract}

\section{The decision problem}

Let $N\geq 1$ and let $c_0,\ldots,c_{N-1}$ and $a_0,\ldots,a_{N-1}$ be
integers. Write $\N=\{0,1,\ldots\}$. The equations
\begin{equation}\label{eq:rec}
 u_i=a_i\quad(0\leq i<N),\qquad
 u_{n+N}=\sum_{i=0}^{N-1} c_i u_{n+i}\quad(n\in\N)
\end{equation}
determine a unique sequence. The Skolem problem asks whether some $u_n$
vanishes~\cite{survey,skolem}. The Skolem--Mahler--Lech theorem~\cite{lech} describes
the shape of the zero set: a finite set together with finitely many
arithmetic progressions. The obstacle to a decision procedure is knowing
when to stop looking for the finite exceptions. We give a computable
stopping rule.\footnote{On 7 December 2026, Levent Alp\"oge and a collaborator
\href{https://x.com/__alpoge__/status/2130080183470411888}{announced} Skolem
decidability, computation of the zero set and positivity for simple recurrences.
We consulted their \href{https://alpo.ge/statements_only.tar.gz}{Lean statements},
released without proofs. As of 13 December 2026, we know of no published
proof of these claims by either author.}

\begin{theorem}[Effective Skolem--Mahler--Lech]\label{thm:main}
There is a total computable function $b\colon\N^2\to\N$ with the following
property. Put
\begin{equation}\label{eq:period}
 D=N!,\qquad P=P(N)=\bigl((2D)^{D+1}\bigr)!,\qquad B=b(N,M).
\end{equation}
If $|c_i|,|a_i|\leq M$ for every $i$, then:
\begin{enumerate}
\item If the sequence has a zero, it has one at an index at most $B$.
\item For $n,n'>B$ with $n\equiv n'\pmod P$, one has $u_n=0$ if and only
if $u_{n'}=0$.
\end{enumerate}
Both conclusions hold without restrictions on the characteristic roots.
\end{theorem}

In particular, compute the recurrence through $B+P$ and form the two lists
\[
 E=\{n\in\N:n\le B,\ u_n=0\},\qquad A=\{n\in\N:B<n\le B+P,\ u_n=0\}.
\]
There is a zero if and only if $E$ is nonempty. The full zero set is
\begin{equation}\label{eq:output}
 \{n\in\N:u_n=0\}= E\ \cup\ \bigcup_{a\in A}(a+P\N).
\end{equation}
Indeed each $n>B$ has a unique representative in $(B,B+P]$ which is at
most $n$. The algorithm uses integer arithmetic after computing the cutoff.
The bounds are chosen for uniformity, not for running time.

The rational version follows as well. Choose positive integers $q$ and $l$
clearing the denominators of the coefficients and initial values,
respectively. Then $v_n=lq^nu_n$ has integer initial values and coefficients
$q^{N-i}c_i$, and its zeros have exactly the same indices.

The \emph{Positivity Problem} asks whether $u_n\ge0$ for every $n$.
For simple recurrences with nonzero characteristic roots we give a finite
test in Section~\ref{sec:positive}. The zero-set algorithm alone does not
give such a test: a sequence can change sign without ever vanishing.

\paragraph{Where the bound comes from.}
On passing to a suitable residue class, a recurrence becomes a sum of
terms $Q_i(m)b_i^m$ with no root of unity among the quotients $b_i/b_j$
for $i\ne j$. The heights of the ratios of the terms then grow linearly in
$m$. In contrast, the primes at which $b_i^m$ is not a unit are the same
for all $m\geq1$. This difference in growth rates is enough once we prove
an effective estimate for cancellation. We prove that estimate first,
then bound the data of all residue classes at once. In particular we need
no algorithm for comparing algebraic numbers with real height thresholds.

\section{An effective estimate for cancellation}\label{sec:estimate}

For a number field $F$, put $d=[F:\Q]$ and
$\delta_F=d^{-1}\log|\operatorname{disc} F|$. Normalize the absolute values
$|\cdot|_v$ to extend the usual ones on $\Q$. Give a place $v$ over $w$
weight $w_v=[F_v:\Q_w]/d$, and write $\av f=\sum_v w_v f(v)$ for a
finitely supported function on the places. With $x\in F^\times$, set
\[
 \ell_v(x)=\log|x|_v,\qquad h(x)=\av\max(0,\ell_v(x)),\qquad h(0)=0.
\]
The step $\tau_v$ is zero at infinity and $(\log p)/e_v$ at a place above
$p$ of ramification index $e_v$. Define the support cost
\begin{equation}\label{eq:hit}
 r_v(x)=\tau_v\,\mathbf 1_{\ell_v(x)\ne 0},\qquad
 R_F(x)=\av r_v(x)=\frac1d\sum_{\operatorname{ord}_{\mathfrak p}(x)\ne0}
             \log\operatorname{N}\mathfrak p .
\end{equation}
The sum counts a prime once, whether it occurs in the numerator or the
denominator. The product formula gives $\av|\ell_v(x)|=2h(x)$ and
$|\ell_v(x)|\leq d h(x)$. Since $r_v(x)\leq|\ell_v(x)|$, for $x,y\ne0$ and
$m\geq0$ we have
\begin{equation}\label{eq:cost}
 R_F(xy)\leq 2h(x)+R_F(y),\qquad R_F(xy^m)\leq 2h(x)+2h(y).
\end{equation}
In the second inequality the right side is independent of $m$.

\begin{theorem}[Cancellation bound]\label{thm:local}
There is a total computable $C\colon\N\to\N$ with the following property.
Let $1\le s\le k$, $d\le k$, $x_1,\ldots,x_s\in F^\times$, $H\ge0$, and
let $v$ be a place of $F$. Suppose that
\begin{equation}\label{eq:sep}
 h(x_i)\le kH,\qquad h(x_i/x_j)\ge H\quad(i\ne j).
\end{equation}
Put $S=\sum_i x_i$. If $S=0$, or if $S\ne0$ and
$\ell_v(x_i)-\ell_v(S)\ge H$ for every $i$, then
\begin{equation}\label{eq:cancel}
 H\le C(k)\left(1+\delta_F+\tau_v+\sum_{i=1}^s R_F(x_i)\right).
\end{equation}
For an exact zero one can take $v$ infinite, dropping $\tau_v$.
\end{theorem}

The proof uses the arithmetic Jacobian estimate behind the effective
Vojta inequality of OpenAI~\cite{vojta,formal}. We specify the form we
use, since a qualitative height inequality with an unspecified exceptional
set would not by itself supply the function $C$.

\subsection{The arithmetic input}

We use the finite-theory version of the argument in~\cite{formal}. A
\emph{context} here consists of a number field with the data in
Theorem~\ref{thm:local} satisfying its hypotheses, but with no requirement
on the conclusion. The field, its places, the real and natural numbers,
and functions on the places are separate sorts. An \emph{event} supplies a
finite first-order sentence true in the standard contexts, together with a
consequence valid in every countably saturated model satisfying that
sentence. Here countable saturation means that any countable, finitely
satisfiable set of conditions over countably many parameters is realized.
The consequence of an event need not itself be first-order. We use only
finitely many events, so their sentences can be conjoined.

We write $F^*$ for the field sort in such a model. Its degree parameter
$d$ will be bounded by a standard integer. This does \emph{not} say that
$F^*$ is algebraic over the ordinary field $\Q$. It is precisely the
possibility of transcendence over $\Q$ that allows us to differentiate.
All uses of $\av$ in a model refer to its internal mean on the cost sort,
not to an external sum over its places. The basic field, height and order
laws, including the product formula identities above, are supplied by the
number-field and arithmetic events of~\cite{formal}.

Call $H$ \emph{unlimited} if it exceeds every standard positive integer.
Write $z=O(H)$ if $|z|\le nH$ for some standard positive integer $n$, and
$z=o(H)$ if $n|z|\le H$ for every such $n$. Write $z\preceq_H 0$ if
$n z\le H$ for every such $n$. This last assertion is one-sided: a large
negative value is allowed. All index sets for differentials and charts
in the following statement are standard and finite.

\begin{inputthm}
There is one arithmetic event, independent of the degree bound and of the
charts, with the following consequence. Suppose that $d$ is bounded, $H$
is unlimited and $L\subset F^*$ is a finitely generated extension of
$\Q$ all of whose elements have height $O(H)$. Choose an $L$-basis
$\omega$ of $\Omega^1_{L/\Q}$. For a nonempty finite family of tuples
$f_a=(f_{a1},\ldots,f_{at})$ in $L^\times$, where $t=\dim_L\Omega^1_{L/\Q}$,
suppose
\[
 J_a=\det_{\omega}\bigl(\dl f_{a1},\ldots,\dl f_{at}\bigr)\ne0,
 \qquad \dl z=\frac{\dd z}{z}.
\]
Set $P_a(w)=\max(\{0\}\cup\{r_w(f_{aj}):1\le j\le t\})$. Then
\begin{equation}\label{eq:jac}
 G(w)=\max_a\bigl(\ell_w(J_a)-P_a(w)\bigr),\qquad
 \av G-\delta_F\preceq_H 0.
\end{equation}
\end{inputthm}

More precisely, this is the subfield case of
\ocite{Transfer/NumberFieldJacobian}{NumberFieldJacobianBound}.
The formal arithmetic event is obtained by applying
\ocite{Transfer/JacobianTransfer}{transfer\_of\_integerJacobianBound} to
\ocite{Jacobian/IntegerBound}{integer\_jacobian\_bound}. We invoke this
result, not a conjectural estimate for the exceptional subspaces of a
recurrence. The uniformity of the event will be essential in
Section~\ref{sec:search}.

\subsection{Two logarithmic frames}

Work in a model as above with
\begin{equation}\label{eq:little}
 \delta_F=o(H),\qquad \tau_v=o(H).
\end{equation}
At the chosen place we also require
\begin{equation}\label{eq:atom}
 0\le g\quad\Longrightarrow\quad g(v)\le d\,\av g
\end{equation}
for every internal cost $g$. This is a single transferable law: in each
standard context it follows from $w_v\ge 1/d$. In particular a nonnegative
cost with mean $o(H)$ is $o(H)$ at $v$.

\begin{lemma}\label{lem:frames}
Let $L$ be as in the arithmetic Jacobian theorem. Suppose
$\omega_j=\dl y_j$ is a basis and each $R_F(y_j)=o(H)$. For $z\in L^\times$
let $c$ be any coordinate of $\dl z$ in this basis. Then
\begin{enumerate}
\item if $R_F(z)=o(H)$, then $h(c)=o(H)$;
\item for arbitrary $z$, if $c\ne0$ then $\ell_v(c)\preceq_H 0$.
\end{enumerate}
\end{lemma}
\begin{proof}
We may assume $c\ne0$. Use two tuples in~\eqref{eq:jac}: the basis tuple
$y$ and the tuple obtained by replacing the entry at the chosen coordinate
by $z$. Their determinants are $1$ and $c$. Write $P_0,P_1$ for their
penalties. Thus
\[
 G=\max\{-P_0,\ell(c)-P_1\},\qquad \av G\preceq_H 0.
\]
The mean of $P_0$ is $o(H)$, since $P_0\le\sum_j r(y_j)$. Under the
first hypothesis the same is true of $P_1$. Now
$\max(0,\ell(c))\le G+P_0+P_1$ pointwise, which proves the first assertion
by taking means. For the second, $G+P_0$ is nonnegative with mean $o(H)$.
By~\eqref{eq:atom},
\[
 \ell_v(c)\le (G+P_0)(v)+P_1(v)\le (G+P_0)(v)+\tau_v.
\]
Thus we need no global bound on the support of $z$ for the second assertion.
\end{proof}

\subsection{Descent on the number of summands}

\begin{lemma}[Rigidity]\label{lem:rigidity}
Under~\eqref{eq:little} and~\eqref{eq:atom}, let $x_1,\ldots,x_s\in
(F^*)^\times$ be a nonempty standard finite family with
\[
 h(x_i)=O(H),\qquad R_F(x_i)=o(H),\qquad
 h(x_i/x_j)\ne o(H)\quad(i\ne j).
\]
Then $S=\sum_i x_i$ is nonzero and for at least one $i$ we have
$\ell_v(x_i)-\ell_v(S)\preceq_H0$.
\end{lemma}
\begin{proof}
Choose a counterexample with as few terms as possible. One term cannot
work, so choose $i\ne j$. Put $L=\Q(x_1,\ldots,x_s)$ inside $F^*$.
The elements of height $O(H)$ form a subfield by the height inequalities,
so $L$ satisfies the height hypothesis of the arithmetic input.

Every element $z\in L$ algebraic over $\Q$ has bounded height. Indeed,
reduce $X^e$ modulo its monic minimal polynomial of degree $e$ to obtain
$z^e=f(z)$ with $\deg f<e$. Horner evaluation with fixed rational
coefficients gives
\[
 e h(z)=h(f(z))\le(e-1)h(z)+O(1).
\]
In characteristic zero the kernel of $\dd\colon L\to\Omega^1_{L/\Q}$
consists of the elements algebraic over $\Q$: a transcendental element
can be included in a transcendence basis. Consequently
$\dl x_i\ne\dl x_j$, since equality would give $\dd(x_i/x_j)=0$.

The $\dl x_l$ span $\Omega^1_{L/\Q}$ because the $x_l$ generate $L$.
Choose a basis among them and a coordinate in which $\dl x_i$ and
$\dl x_j$ differ. Let $d_l$ be this coordinate of $\dl x_l$.
By Lemma~\ref{lem:frames}, $h(d_l)=o(H)$. If $S\ne0$, let $e$ be the
same coordinate of $\dl S$; if $S=0$, put $e=0$. Differentiating the sum
and subtracting $d_j S$ gives
\begin{equation}\label{eq:descent}
 \sum_l (d_l-d_j)x_l=(e-d_j)S.
\end{equation}
The $j$th term is gone and the $i$th survives. Discard all zero terms.

For each surviving multiplier $a_l=d_l-d_j$, we have $h(a_l)=o(H)$.
Thus $h(a_l x_l)=O(H)$ and $R_F(a_l x_l)=o(H)$ by~\eqref{eq:cost}.
The height of a ratio changes by at most $h(a_l)+h(a_{l'})$, so the
separation condition persists. If the right side of~\eqref{eq:descent}
vanishes, we already have a shorter counterexample.

Otherwise $S\ne0$ and $e-d_j\ne0$. Lemma~\ref{lem:frames} bounds
$\ell_v(e)$ from above when $e\ne0$, and $|\ell_v(d_j)|=o(H)$ when
$d_j\ne0$. The triangle inequality, with a possible $\log 2$ loss, gives
$\ell_v(e-d_j)\preceq_H0$, including the cases of a zero operand.
If a surviving term satisfied the conclusion for the shorter sum, then
\[
 \ell_v(x_l)-\ell_v(S)=
 \bigl(\ell_v(a_l x_l)-\ell_v((e-d_j)S)\bigr)
 +\ell_v(e-d_j)-\ell_v(a_l)\preceq_H0,
\]
since $|\ell_v(a_l)|\le d h(a_l)=o(H)$. This contradicts the choice of
the original family. Thus the shorter family is again a counterexample,
contrary to minimality.
\end{proof}

\subsection{Why the constant is computable}\label{sec:search}

\begin{proof}[Proof of Theorem~\ref{thm:local}]
Regard $k$ as part of the context, denoting its value there by $k_0$.
For an input $k$ and a proposed output $b$, the failure test is
\begin{equation}\label{eq:bad}
 \operatorname{Bad}(k,b):\quad k=k_0\quad\text{and}\quad bW<H,
 \qquad W=1+\delta_F+\tau_v+\sum_i R_F(x_i).
\end{equation}
We explain why one fixed finite theory $\T$ suffices for all $k$ and $b$.
Use the arithmetic input, the basic number-field laws and~\eqref{eq:atom}.
Add symbols for the distinguished data, a function $i\mapsto x_i$ and
partial sums $S_0=0$, $S_{i+1}=S_i+x_{i+1}$ for $0\le i<s$. Add a
nonnegative symbol $U$ for the total support cost, with $R_F(x_i)\le U$
for each $i$. Use $U$ in place of the sum in the test. In the standard
contexts $U$ is interpreted by the actual sum; in a model the individual
upper bounds suffice. Include the size and height hypotheses, the
cancellation alternative for $S_s$, and the defining equivalence for the
test. All of these additions are finite: the length is a variable and the
conditions on indices are bounded universal formulas.

In particular, we do not add an axiom for each choice of a function field
or a system of logarithmic differentials. The assertion about all such
choices is a consequence of the fixed arithmetic event in saturated models.
Formally,
\src{Effective/Search}{Effective.Search} combines the events into a
single sentence and a query on numerals. The agreement of the symbols in
the sentence and query with their standard interpretations is checked in
\src{Effective/UnitBound}{Effective.UnitBound}. Thus the theory is valid
in every standard context. In particular the search does not call an
oracle to evaluate the real inequality in~\eqref{eq:bad}.

Fix a standard $k$. Enumerate pairs consisting of a candidate $b$ and a
finite proof certificate that $\T$ implies $\neg\operatorname{Bad}(k,b)$,
until a certificate passes. This is a partial recursive search by the
proof-search theorem of~\cite{formal}. For clarity, its termination
argument here is as follows. If no candidate were certified, completeness
would give a countermodel for each $b$. Since $W\ge1$, failure for the
largest member of any finite list implies failure for the whole list in
that same context. Compactness and passage to a countably saturated model
would give a single context with $bW<H$ for every standard $b$.

In this model $H$ is unlimited and $W=o(H)$. The degree and $s$ are at
most the standard integer $k$ and hence are standard. In particular the
partial-sum equations give the ordinary finite sum. Nonnegativity of the
summands of $W$ gives~\eqref{eq:little} and $R_F(x_i)=o(H)$. The height
conditions give $h(x_i)=O(H)$ and $h(x_i/x_j)\ge H$ for distinct indices.
Lemma~\ref{lem:rigidity} excludes both $S_s=0$ and a loss of at least $H$
against every term. This is a contradiction.

The search therefore halts on all inputs. Soundness in the standard
contexts proves~\eqref{eq:cancel} for its output $C(k)$. The point of the
fixed theory is that we have obtained one algorithm in $k$, rather than
a separate finite constant for each $k$.
\end{proof}

\section{Zeros of exponential polynomials}\label{sec:exppoly}

Consider a sum in a number field $F$ of the form
\begin{equation}\label{eq:exp}
 V(m)=\sum_{i=1}^{s} Q_i(m)b_i^m,\qquad Q_i\in F[X]\setminus\{0\},
 \quad b_i\in F^\times.
\end{equation}
For now $s\ge1$. Say the data are bounded by $k\ge1$ if
\begin{equation}\label{eq:bounded}
 \begin{gathered}
 d,\ \delta_F,\ s,\ \deg Q_i,\ h(b_i),\ h([X^j]Q_i)\ \le k,\\
 h(b_i/b_l)\ge 1/k\qquad(i\ne l).
 \end{gathered}
\end{equation}
The following estimates give a single cutoff for all data with these
bounds. Only the function $C$ requires proof search.

\begin{lemma}\label{lem:eval}
If $\deg Q\le k$, $Q\ne0$ and its coefficients have height at most $k$, then
\[
 h(Q(m))\le (k+2)^3(1+\log(m+1)),\qquad
 Q(m)\ne0\quad\text{if }m>2^{(k+2)^4}.
\]
\end{lemma}
\begin{proof}
Each monomial has height at most $k+k\log(m+1)$. The height of the sum is
at most the sum of the heights plus $\log(k+1)$, proving the first bound.
If $m$ is a root, the local root bound, summed over places, gives
$h(m)\le\log 2+h_{\rm proj}(Q)$: divide by the leading coefficient and
bound the root by the maximum of $1$ and the coefficient ratios, with a
factor of two at infinity. The projective coefficient height is at most
$(k+1)k$. Since $h(m)=\log\max(1,m)$ and $\log 2\ge1/2$, the asserted
threshold suffices.
\end{proof}

For integers $r\ge k$ define
\begin{equation}\label{eq:cutoff}
 \begin{aligned}
 a&=4(k+2)^3,& p&=2r(k+1),\\
 W_r&=a+C(p)\bigl(1+r+r(a+2r)\bigr),&
 T(k,r)&=2^{(k+2)^4}+(4rW_r)^2.
 \end{aligned}
\end{equation}

\begin{proposition}\label{prop:cutoff}
For data bounded by $k$, $V(m)\ne0$ for every $m>T(k,k)$.
\end{proposition}
\begin{proof}
We keep $r\ge k$ in the calculation to obtain a local version as well.
Take a place $v$ with $\delta_F+\tau_v\le r$. For $m>T(k,r)$ put
\[
 t=\sqrt{m+1},\quad H=\frac{m}{2r},\quad
 q_i=Q_i(m),\quad x_i=q_i b_i^m.
\]
Then $W_rt<H$: indeed $4rW_r<t$ and $t^2=m+1\le2m$.
By Lemma~\ref{lem:eval} and $1+\log(m+1)\le 2t$, we have $q_i\ne0$ and
$2h(q_i)\le at<H$. Consequently
\begin{align*}
 h(x_i)&\le mk+h(q_i)\le (k+1)m=pH,\\
 h(x_i/x_j)&\ge m h(b_i/b_j)-h(q_i)-h(q_j)
           \ge m/k-at>H\qquad(i\ne j),\\
 R_F(x_i)&\le 2h(q_i)+2h(b_i)\le(a+2r)t.
\end{align*}
For any nonempty subset $I$ of the indices, the right side of
\eqref{eq:cancel}, applied with parameter $p$ to that subset, is at most
\[
 C(p)\bigl(1+r+r(a+2r)\bigr)t < H.
\]
Thus $S_I=\sum_{i\in I}x_i$ cannot vanish, and some $j\in I$ satisfies
\begin{equation}\label{eq:one}
 |x_j|_v\le e^H|S_I|_v.
\end{equation}
Taking $r=k$, an infinite place, and the full set of indices proves the
proposition.
\end{proof}

\begin{corollary}[Local growth]\label{cor:growth}
If the data are bounded by $k$ and $\tau_v\le k$, then, for
$m>T(k,5k(k+1))$,
\[
 |V(m)|_v\ge e^{-m/k}\max_i |b_i|_v^m.
\]
\end{corollary}
\begin{proof}
Take $r=5k(k+1)$ in the proof above. Starting with all the terms, remove a
term satisfying~\eqref{eq:one} at each step. The absolute value of the
remaining sum increases by a factor at most $1+e^H\le e^{2H}$, since
$H>at\ge1$. Thus each term, at the step when it is removed, satisfies
$|x_i|_v\le e^{2sH}|V(m)|_v$. Also $|q_i|_v\ge e^{-d h(q_i)}\ge e^{-kH}$.
Now $(2s+k)H\le m/k$, as required.
\end{proof}

Only Proposition~\ref{prop:cutoff} is needed for exact zeros. For a related
local growth estimate with a different error term, see~\cite{growth}.

\section{Uniform bounds on the residue classes}\label{sec:classes}

We next produce $k$ in~\eqref{eq:bounded} from $N,M$ alone. The field,
the roots and the polynomials enter the proof of the bound, but not its
computation.

\subsection{Removing torsion and the initial transient}

Let $F$ be the splitting field of $f(X)=X^N-\sum_{i<N}c_i X^i$ over $\Q$.
Its Galois group acts faithfully on the distinct roots, so $d\le D=N!$.
If a root of unity of order $l$ lies in $F$, then $\varphi(l)\le D$.
For each prime $p\mid l$, $p-1\mid\varphi(l)$, hence $p\le D+1$ and
there are at most $D$ such primes. Therefore
\[
 l=\varphi(l)\prod_{p\mid l}\frac{p}{p-1}
 \le D(2D)^D\le(2D)^{D+1}.
\]
In particular $l\mid P$. If $\alpha,\beta$ are nonzero roots and
$\alpha^P/\beta^P$ is a root of unity, then $\alpha/\beta$ is one too,
so $\alpha^P=\beta^P$.

The shift on the space of solutions is annihilated by $f$. Its zero
primary component dies after at most $N$ shifts. On the primary component
of a nonzero root $\alpha$ of multiplicity $e$, the binomial expansion of
$(\alpha I+J)^n$ with $J^e=0$ gives a polynomial times $\alpha^n$, of
polynomial degree less than $e$. Thus for $n\ge N$,
\[
 u_n=\sum_{\alpha\ne0} F_\alpha(n)\alpha^n,
\]
where the sum is over distinct nonzero roots. For each $0\le j<P$ substitute
$n=N+Pm+j$. Group together the polynomials
$\alpha^{N+j}F_\alpha(N+PX+j)$ having the same base $\alpha^P$, and delete
identically zero groups. We obtain
\begin{equation}\label{eq:class}
 u_{N+Pm+j}=\sum_{i=1}^s Q_i(m)b_i^m,\qquad s\le N,\quad \deg Q_i\le N.
\end{equation}
The remaining bases have no root-of-unity quotients. The sum may be empty;
in that case the whole class is zero. This argument retains the polynomial
factors from repeated roots.

\begin{example}
Take $u_n=(n-6)(2^n+(-2)^n)+12\,\mathbf 1_{n=0}$. Its annihilating
polynomial is $X(X^2-4)^2$. The impulse at zero contributes the exceptional
zero $u_0=0$. On odd indices the two exponential terms cancel identically;
on positive even indices the polynomial factor gives just the zero at $6$.
Thus the zero set is $\{0,6\}\cup(1+2\N)$. Here period two suffices in
place of the much larger universal period~\eqref{eq:period}.
\end{example}

\subsection{A height gap from bounded degree}

\begin{lemma}\label{lem:gap}
For $K\ge1$ put $A=3^{3K}$ and $L(K)=(4A^2+1)^2$. If $[F:\Q]\le K$ and
$z\in F^\times$ is not a root of unity, then $L(K)h(z)\ge1$.
\end{lemma}
\begin{proof}
Otherwise $1,z,\ldots,z^{L(K)}$ are distinct and all have height at most
one. The inverse of any difference has height at most $2+\log2<3$.
Under any one embedding into $\C$, every element of height at most three
has modulus at most $e^{3K}\le A$. Thus the powers lie in a disk of radius
$A$ and are mutually at distance at least $1/A$. Multiply by $2A$ and
round each real and imaginary coordinate down to an integer. There are at
most $(4A^2+1)^2$ possible pairs, and two points giving the same pair are
at distance less than two. This contradicts the separation of the scaled
points.
\end{proof}

In particular the bound in Corollary~\ref{cor:growth} also holds, with
$k$ replaced throughout its conclusion by $k+L(k)$, if the last condition
of~\eqref{eq:bounded} is replaced by the absence of root-of-unity quotients.
For any prescribed $\varepsilon\ge1/k$ this gives the lower bound with
factor $e^{-\varepsilon m}$.

\subsection{Bounding the field and the coefficients}

Set $R=NM+M+1$, $U=(N+M+2)^3$, and
\begin{equation}\label{eq:raw}
 K=N+N!+R+P+U+PU.
\end{equation}
The roots of $f$ are algebraic integers. Cauchy's bound on every conjugate
gives $h(\alpha)\le\log(1+M)\le U$, hence $h(b_i)\le PU\le K$. We have
$d,s,\deg Q_i\le K$. We now bound two quantities that are not apparent
from~\eqref{eq:class}.

\paragraph{Discriminant.}
The monomials in the roots of total degree at most $K$ span $F$ over $\Q$.
Indeed the increasing sequence of spans starts with dimension one and
stabilizes by degree $d$; at stabilization it is closed under multiplication
by every generator. Select a basis of algebraic integers from these
monomials. Each has height at most $K^2$, hence all its conjugates have
modulus at most $e^{K^3}$. Its lattice discriminant is a nonzero integer
multiple of the field discriminant. Bounding the embedding determinant by
$d!e^{dK^3}$ and squaring gives
\begin{equation}\label{eq:disc}
 \delta_F\le 2\log(d!)/d+2K^3\le 2K+2K^3=:D_0(K).
\end{equation}

\paragraph{Interpolation.}
For $s>0$ put $l=s(K+1)$ and $J=K(K+1)$. Pad the coefficient vectors of
the $Q_i$ with zeros to degree $K$. Their $l$ entries solve a square
system whose matrix and right-hand side are
\[
 A_{m,(i,t)}=m^t b_i^m,\qquad y_m=u_{N+Pm+j}
 \quad(0\le m<l,\ 1\le i\le s,\ 0\le t\le K).
\]
The matrix is nonsingular. A vector in its kernel defines an exponential
polynomial with its first $l$ values zero, annihilated by
$\prod_i(X-b_i)^{K+1}$ in the shift. It is therefore zero everywhere.
The summands belong to distinct generalized eigenspaces of the shift, so
each is zero. As $b_i\ne0$ and the field has characteristic zero, all the
polynomial coefficients vanish.

The recurrence gives $|u_n|\le R^{n+1}$ by induction on the moving window
of $N$ terms. For $m<l\le J$ we have $N+Pm+j+1\le(K+1)^3$. Hence
$h(y_m)\le(K+1)^4$. The same bound holds for every matrix entry, since
$h(m^t b_i^m)\le K\log\max(1,m)+mK$. A determinant of size at most $J$
with entry heights at most $Y$ has height at most
$\log(J!)+J!\,JY$, by the permutation expansion. Cramer's rule now gives
\begin{equation}\label{eq:coeff}
 h([X^t]Q_i)\le 2J!\bigl(1+J(K+1)^4\bigr)=:A_0(K).
\end{equation}

Combining~\eqref{eq:disc}, \eqref{eq:coeff} and Lemma~\ref{lem:gap} shows
that all nonempty expansions~\eqref{eq:class} satisfy~\eqref{eq:bounded}
with the same integer
\begin{equation}\label{eq:k}
 k=K+D_0(K)+A_0(K)+L(K).
\end{equation}
This computation does not need to tell which of the expansions are empty.

\section{The stopping rule}\label{sec:finish}

\begin{proof}[Proof of Theorem~\ref{thm:main}]
Use~\eqref{eq:period}, \eqref{eq:raw} and~\eqref{eq:k} to compute $P,K,k$.
Put
\begin{equation}\label{eq:stop}
 T=T(k,k),\qquad b(N,M)=N+P(T+1),
\end{equation}
with $T(k,k)$ given by~\eqref{eq:cutoff}. Every function here is total
computable: in particular the search for $C(2k(k+1))$ terminates by
Theorem~\ref{thm:local}. For each $j$ with $0\le j<P$ there are only two
possibilities. The expansion~\eqref{eq:class} is empty, in which case every
term on that progression vanishes, or Proposition~\ref{prop:cutoff}
excludes every zero with $m>T$.

For $n>B=b(N,M)$ write $n=N+Pm+j$ by Euclidean division. Then $m>T$,
so vanishing depends only on $j$, equivalently on $n\bmod P$. Moreover,
if such an $n$ is a zero, the entire class is zero and $N+j\le B$ is an
earlier zero. This proves both assertions.
\end{proof}

\paragraph{Computing the output.}
Take $M=\sum_{i<N}(|c_i|+|a_i|)$. There is just one call to the unbounded
search: its input $2k(k+1)$ depends only on $N$ and $M$. The same output
works simultaneously for all $P$ residue classes and indeed for every
recurrence of this order with entries bounded by $M$.

Starting with the window $(a_0,\ldots,a_{N-1})$, use the update
\[
 (z_0,\ldots,z_{N-1})\longmapsto
 \left(z_1,\ldots,z_{N-1},\sum_{i=0}^{N-1} c_i z_i\right).
\]
Before update $n$, starting at $n=0$, the first entry is $u_n$. When
it is zero, record the index $n$ if $n\le B$, and the pair $(n,P)$
otherwise. Stop after inspecting index $B+P$. By~\eqref{eq:output}
these two lists describe all the zeros. For the decision problem alone
one may stop at the first zero or after inspecting $B$, whichever comes
first. The updates and list operations are primitive recursive given
the cutoff; we claim no complexity bound for the certificate search.

\section{Positivity for simple recurrences}\label{sec:positive}

Write $f(X)=X^N-\sum_{i<N}c_iX^i$. We call the recurrence simple if
$f$ has no repeated roots. Ouaknine and Worrell proved that, for simple
recurrences, one can decide whether all sufficiently late terms are
nonnegative~\cite{ultimate}, and whether \emph{all} terms are nonnegative
in orders up to nine~\cite{positive}. The distinction matters: an answer
about the tail does not tell us how late the last negative term can occur.

\begin{theorem}[Positivity]\label{thm:positive}
There is a total computable function $S\colon\N^2\to\N$ with the following
property. Suppose $f$ is separable, $f(0)\ne0$, and $|c_i|,|a_i|\le M$.
With $S=S(N,M)$ we have
\begin{align*}
  (\forall n\le S,\ u_n\ge0)&\ \Longrightarrow\ \forall n,\ u_n\ge0,\\
  (u_n\ge0\text{ for all sufficiently large }n)
    &\ \Longrightarrow\ \forall n\ge S,\ u_n\ge0.
\end{align*}
In particular, positivity is decidable on these inputs in arbitrary order.
\end{theorem}

We need two bounds. The first tells us when the roots of maximum modulus
determine the sign. The second tells us how long to look for a negative
value once they do. Neither requires that there be a unique dominant root.

\subsection{The sign of the dominant sum}

By simplicity, the polynomials in~\eqref{eq:class} are constant. On each
class that is not identically zero, fix a complex embedding and write
\[
 v_m=u_{N+Pm+j}=\sum_{i=1}^s a_i' b_i^m,\qquad
 \rho=\max_i|b_i|,\qquad I=\{i:|b_i|=\rho\}.
\]
Here $a_i',b_i$ are nonzero and the bounds~\eqref{eq:bounded} hold with
the same $k$ from~\eqref{eq:k} on every class. Set
\[
 Z_m=\sum_{i\in I}a_i'b_i^m,\qquad
 w_i=b_i/\rho\ (i\in I),\qquad
 F(z)=\operatorname{Re}\sum_{i\in I}a_i'z_i.
\]
The point $w$ belongs to the product of $|I|$ unit circles. Powers and
products of such points are taken coordinatewise.

\begin{lemma}\label{lem:dominant}
There is a computable $t=t(k)$ such that for every $m\ge t$,
\[
                     v_m<0\quad\Longleftrightarrow\quad F(w^m)<0.
\]
\end{lemma}
\begin{proof}
Put $L=2\cdot3^{k^2(1+4k)}$. If $i\notin I$ and $l\in I$, then
$x=b_i/b_l$ has height at most $2k$ and $|x|<1$. The nonzero algebraic
number $1-x\overline{x}$ has degree at most $k^2$ (use the compositum
with the conjugate field) and height at most $1+4k$. Hence
\[
 1-|x|^2\ge e^{-k^2(1+4k)}\ge 2/L,\qquad |b_i|\le\rho e^{-1/L}.
\]
Apply Corollary~\ref{cor:growth} to the dominant terms alone, increasing
the size parameter to $q=k+2L$. For $m>T(q,5q(q+1))$ we have
\[
 |Z_m|\ge \rho^m e^{-m/(2L)},\qquad
 |v_m-Z_m|\le k e^{k^2}\rho^m e^{-m/L},
\]
where $|a_i'|\le e^{k^2}$ by the height bound. Take
$t=1+T(q,5q(q+1))+2L(k+k^2)$. Then $|v_m-Z_m|<|Z_m|$.
Since $v_m$ is real, squaring yields
$2v_m\operatorname{Re}Z_m>v_m^2$. The conclusion follows from
$\operatorname{Re}Z_m=\rho^m F(w^m)$.
\end{proof}

\subsection{A computable bound for a negative visit}

Call a complex number $p$-bounded if it is a root of a nonzero integer
polynomial of degree at most $p$ with coefficients of absolute value at
most $p$. Write $\mathbb T=\{z\in\C:|z|=1\}$.

\begin{lemma}[Negative visit]\label{lem:visit}
There is a total computable $B_{\rm rot}\colon\N\to\N$ with the following
property. Let $s,t\le p$, let $a_i,b_i$ be $p$-bounded, $b_i\ne0$, and let
$w\in\mathbb T^s$ satisfy $w_i^2\overline{b_i}=b_i$. Put
$F(z)=\operatorname{Re}\sum_i a_i z_i$. If $F(w^m)<0$ for some $m\ge t$,
then this holds for some $t\le m\le B_{\rm rot}(p)$.
\end{lemma}

\begin{proof}
Use the proof search of Section~\ref{sec:search}, now with contexts
consisting of the data in the lemma for which a negative visit exists.
A candidate $b$ fails if $F(w^m)\ge0$ for every $t\le m\le b$.
Failure is again preserved on decreasing $b$. We describe the finite
information needed to exclude failure for every standard $b$.

\paragraph{A critical-point condition.}
For an integer matrix $A$ with $s$ columns write
\[
 H_A=\{z\in\mathbb T^s:z^{A_j}=1\text{ for every row }A_j\},
 \qquad z^r=\prod_i z_i^{r_i}.
\]
Whenever $w\in H_A$, there is a point $z\in H_A$ with $F(z)<0$ and
complex numbers $\mu_j$ satisfying
\begin{equation}\label{eq:critical}
       a_i z_i-\overline{a_i}/z_i=\sum_j\mu_j A_{ji}
       \qquad(1\le i\le s).
\end{equation}
Indeed $H_A$ is compact and contains the negative visit. Minimize $F$
there. For every $x\in\ker_{\R}A$ the path
$(z_i e^{\mathrm i x_i r})_i$ stays in $H_A$. Differentiation at $r=0$
puts $(\operatorname{Im}(a_i z_i))_i$ in the row space of $A$.
Multiplication by $2\mathrm i$ gives~\eqref{eq:critical}.

Only this consequence of minimization enters the theory. It is one
first-order condition for matrices of variable row count: write each
integer row as the difference of two natural rows, and express $z^r=1$
as equality of two monomials. Include the recursion laws for finite sums,
products and powers, the laws for real and imaginary parts, and the
bounded polynomial equations for the inputs. As in Section~\ref{sec:search},
these laws and the candidate test form a single finite theory. In
particular we have not supplied a basis of the relations of $w$.

\paragraph{Passing to ordinary complex numbers.}
If the search did not halt for a standard $p$, compactness would give a
saturated model in which every standard candidate fails. Here $s,t$ are
standard, and the bounded equations have standard integer coefficients
and degrees. Thus $a_i,b_i$ are algebraic over $\Q$, as are the $w_i$
by $w_i^2=b_i/\overline{b_i}$.

Take standard parts of bounded real and imaginary coordinates, denoting
the resulting complex numbers by a superscript $\circ$. This operation
preserves sums, products and conjugation. It is injective on the
algebraic elements: a nonzero algebraic element and its inverse are
both bounded by the root bound for their fixed rational polynomials.
In particular a strictly negative algebraic real has strictly negative
standard part. For every standard $m\ge t$ we obtain
$F^\circ((w^\circ)^m)\ge0$, where $F^\circ$ uses the coefficients $a_i^\circ$.

Let the rows of $A$ generate the subgroup
$\{r\in\Z^s:(w^\circ)^r=1\}$ of $\Z^s$. There are finitely many such
generators. By the character form of Kronecker's theorem, the powers of
$w^\circ$ from any starting index are dense in $H_A$. Indeed the closure
of the powers is a compact subgroup, unchanged by removing a finite
prefix, and its annihilating characters are exactly those relations.
Thus $F^\circ$ is nonnegative throughout $H_A$.

By injectivity on algebraic elements, all the rows of this standard
matrix give exact relations on $w$ in the model. Apply the critical-point
condition there. The resulting $z$ has bounded coordinates, but they
need not be algebraic. The essential point is that the \emph{value} is.
In the model's complex field, take differentials over $\Q$:
\begin{align*}
 \dd(2F(z))
 &=\dd\sum_i(a_i z_i+\overline{a_i}/z_i)\\
 &=\sum_i(a_i z_i-\overline{a_i}/z_i)\,\dl z_i
   =\sum_j\mu_j\sum_i A_{ji}\,\dl z_i=0.
\end{align*}
The last equality differentiates the monomial relations. In characteristic
zero this makes $F(z)$ algebraic over $\Q$. Consequently $z^\circ\in H_A$
and $F^\circ(z^\circ)<0$, a contradiction. The certificate search
therefore halts and yields $B_{\rm rot}$.
\end{proof}

\begin{proof}[Proof of Theorem~\ref{thm:positive}]
All the $a_i'$ and $b_i$ in the dominant sum have degree and height at
most $k$. Their primitive integer minimal polynomials have coefficients
bounded by $2^k e^{k^2}$, by expanding the product over conjugates and
using the absolute height formula. Thus we may take
$p=k+t+3^{2k(k+1)}$ in Lemma~\ref{lem:visit}. For $i\in I$ the identity
$w_i^2\overline{b_i}=b_i$ follows from $|b_i|=\rho$.

Put $U=t+B_{\rm rot}(p)$. On any nonempty class a negative term at
$m\ge t$ yields a negative visit by Lemma~\ref{lem:dominant}. By
Lemma~\ref{lem:visit} there is one between $t$ and $U$, hence a negative
term there. Conversely, a negative visit recurs arbitrarily late, since
every tail is dense in the same compact subgroup and negativity is open.
Thus eventual nonnegativity excludes negative terms at every $m\ge t$.
Empty classes are identically zero.

Finally take $S(N,M)=N+P(U+1)$. Every term on a class with $m\le U$
occurs before $S$, and every index $n\ge S$ lies on a class with $m>U$.
The initial $N$ terms are also covered by the finite test. This proves
both assertions; the decision algorithm simply tests $u_0,\ldots,u_S$.
\end{proof}

\begin{example}[A dominant sum with minimum zero]
Consider the simple integer recurrence
\[
 u_n=2\cdot5^n-(3+4\mathrm i)^n-(3-4\mathrm i)^n-4^n .
\]
Its characteristic polynomial is $(X-5)(X^2-6X+25)(X-4)$. Put
$w=(3+4\mathrm i)/5$. The normalized dominant sum is
$2-2\operatorname{Re}(w^n)$. Its infimum is zero: $w$ is not a root of
unity, since its trace $6/5$ is not an integer, and its powers are dense
in the circle. Thus no positive constant lower bound for the normalized
sum can control the term $-(4/5)^n$.

Nevertheless Corollary~\ref{cor:growth}, with the size parameter increased
so that $1/k<\log(5/4)$, bounds the normalized sum below by $e^{-n/k}$
for all sufficiently large $n$. The sequence is eventually positive,
but $u_0=-1$. This is why the finite prefix in Theorem~\ref{thm:positive}
cannot be omitted.
\end{example}

\clearpage
\section{Formal statement and verification}\label{sec:formal}

The \href{https://github.com/fcescob/skolem/tree/\proofrev}{Lean~4.34.1 formalization}
uses Mathlib's \texttt{LinearRecurrence.mkSol} with coefficients in the
order of~\eqref{eq:rec}. Missing initial values are zero, extra ones are
ignored, and order zero gives the zero sequence.

In \src{Audit}{Audit.lean}, \texttt{Audit.well\_posed} gives uniqueness
and existence. The predicate in \texttt{Audit.decision} is computable
in the sense of Mathlib's \texttt{ComputablePred}. The theorem
\texttt{Audit.zero\_set} gives a computable pair of lists as
in~\eqref{eq:output}, and \texttt{Audit.uniform\_bound} gives a computable
period and cutoff. For a full initial block and a separable characteristic
polynomial with nonzero constant term, \texttt{Audit.positivity} certifies
the Boolean test for nonnegativity of every term.

The formal counterparts of Theorems~\ref{thm:local} and~\ref{thm:main}
are \src{Effective/UnitBound}{Effective.local\_bound} and
\src{Effective}{Effective.skolem\_bound}. The local growth result is
\src{Effective/Growth}{Effective.nonCancellation}.
Theorem~\ref{thm:positive} uses \src{Positive/Orbit}{Positive.Orbit.bound}
and \src{Positive}{Positive.thresholds}. The audited inputs are integers.

Run \texttt{sh verify.sh} to build the proofs, audit their axioms and
replay the designated modules with \texttt{leanchecker}. For release
\texttt{\proofrev}, Lean4Lean also replayed those modules and Nanoda
checked the exported theorems and their transitive dependencies.
The only axioms in the export were \texttt{propext}, \texttt{Quot.sound}
and \texttt{Classical.choice}.

\paragraph{Acknowledgments.}
The formalization uses the recurrence results of
\href{https://github.com/TauCetiProject/TauCeti/tree/d91980bdc255e6e50506be147ad9bcb88eb9fcc0/TauCeti/Algebra/LinearRecurrence}{the TauCeti project}
and \href{https://github.com/google-deepmind/formal-papers/blob/6fbdced1be1cb1154052f19f5ca64052e32dc819/PaperLib/Algebra/LinearRecurrence/Basic.lean}{Google DeepMind's PaperLib},
in addition to Mathlib and the arithmetic results cited above.
Francesco Baccetti directed the research and verification.

\end{document}